\documentclass{amsart}

\usepackage[T1]{fontenc}
\usepackage{lmodern}
\usepackage{amsmath,amssymb,amsthm}
\usepackage{microtype}
\usepackage{xcolor}
\usepackage[colorlinks=true,allcolors=blue!45!black]{hyperref}
\usepackage{orcidlink}

\hypersetup{
  pdftitle={Unbounded solutions with decaying gradient for uniformly elliptic equations in R3},
  pdfauthor={Enrico Caneti}
}

\theoremstyle{plain}
\newtheorem{theorem}{Theorem}[section]
\newtheorem{corollary}[theorem]{Corollary}
\newtheorem{lemma}[theorem]{Lemma}

\theoremstyle{remark}
\newtheorem{remark}[theorem]{Remark}

\numberwithin{equation}{section}

\newcommand{\R}{\mathbb R}
\newcommand{\Sph}{\mathbb S^2}
\newcommand{\Sym}{\mathrm{Sym}_3}
\newcommand{\eps}{\varepsilon}
\newcommand{\tr}{\operatorname{tr}}
\newcommand{\op}{\mathrm{op}}
\newcommand{\normop}[1]{\lVert #1\rVert_{\op}}
\newcommand{\norminf}[1]{\lVert #1\rVert_{\infty}}

\title[Unbounded solutions with decaying gradient in $\R^3$]
{Unbounded solutions with decaying gradient for uniformly elliptic equations in $\R^3$}
\author[Enrico Caneti]{Enrico Caneti\,\orcidlink{0009-0001-2651-6190}}
\address{Dipartimento di Matematica, Universit\`a di Bologna,
Piazza di Porta S. Donato 5, 40126 Bologna, Italy}
\email{enrico.caneti2@unibo.it}
\date{December 12, 2026}

\begin{document}

\begin{abstract}
For each $0<\alpha<1$ we construct a smooth unbounded solution $u$
of a linear uniformly elliptic equation in nondivergence form on
$\R^3$ with smooth coefficients. Outside the unit ball, $u$ is
homogeneous of degree $\alpha$ and the coefficients are constant
along rays. Thus $Du$ tends to zero at infinity, answering a question
of Mooney. We obtain examples with $Du\in L^p(\R^3)$ for each $p>3$.
For $1\le p\le3$ this condition forces $u$ to be constant.
\end{abstract}

\maketitle

\section{Introduction}

An entire harmonic function with bounded gradient is affine by Liouville's
theorem applied to its first derivatives. We ask if the same holds for solutions of
\begin{equation}\label{eq}
 A(x):D^2u(x)=\sum_{i,j=1}^n A_{ij}(x)\,\partial_{ij}u(x)=0
 \qquad\text{in }\R^n,
\end{equation}
where $A$ is symmetric and $\lambda I\le A(x)\le\Lambda I$ for some
$0<\lambda\le\Lambda<\infty$. Bounded solutions are still constant by
the Krylov--Safonov estimate. When $A$ varies with $x$, however, the
derivatives of $u$ need no longer solve \eqref{eq}.

In the plane, set $v=u_1$ and solve \eqref{eq} for $u_{22}$, as in
\cite[Remark~2.1]{M}. We obtain
\[
 B Dv=\binom{-u_{22}}{u_{12}},
 \qquad B=\frac{1}{A_{22}}
 \begin{pmatrix} A_{11}&2A_{12}\\ 0&A_{22}\end{pmatrix}.
\]
Thus $\operatorname{div}(BDv)=-\partial_1u_{22}+\partial_2u_{12}=0$
in distributions. Even for measurable $A$, $B$ is bounded with uniformly
elliptic symmetric part $A/A_{22}$. If $u_1$ is bounded, the Liouville
theorem for divergence form equations implies that it is constant
\cite[\S8.9]{GT}, \cite[Remark~4.3]{Go}. The same holds for $u_2$.

The gradient of a smooth one-homogeneous function on
$\R^n\setminus\{0\}$ is constant along rays. In $\R^4$ the function
\[
 \frac{x_1^2+x_2^2-x_3^2-x_4^2}{|x|}
\]
solves \eqref{eq} off the origin for a suitable $A$ \cite[\S1]{HNY}.
In $\R^3$, Han, Nadirashvili and Yuan \cite[Theorem~1.1]{HNY} proved
that every one-homogeneous strong solution of \eqref{eq} in
$W^{2,2}_{\mathrm{loc}}(\R^3)$ is linear. Guan, Wang and Zhang
\cite[Theorem~3]{GWZ} gave a proof on the sphere. For one-homogeneous
solutions of class $C^2$ off the origin, G\'alvez and Mira
\cite[Theorem~1.2]{GM} proved linearity even for positive definite
coefficients on $\Sph$ with integrable ellipticity ratio.

What happens in $\R^3$ if we drop homogeneity and only assume that
$Du$ is bounded? Mooney raised this question in \cite[Remark~2.1]{M}.
We show that $u$ need not be affine, even if $Du$ tends to zero at
infinity. We write $\Sym$ for the space of real symmetric $3\times3$
matrices.

\begin{theorem}\label{main}
Let $0<\alpha<1$. There exist $A\in C^\infty(\R^3;\Sym)$ and
$u\in C^\infty(\R^3)$ satisfying \eqref{eq} at every point, with
$\lambda I\le A\le\Lambda I$ in $\R^3$. For $r\ge1$ and $\omega\in\Sph$,
\[
 u(r\omega)=r^\alpha u(\omega),\qquad A(r\omega)=A(\omega).
\]
Moreover,
\begin{equation}\label{growth}
  \max_{|x|=r}|u(x)|=r^\alpha,\qquad
  c\,r^{\alpha-1}\le |Du(r\omega)|\le C\,r^{\alpha-1}.
\end{equation}
The positive constants $\lambda,\Lambda,c$ and $C$ depend only on $\alpha$.
\end{theorem}

The starting point is Safonov's $\alpha$-homogeneous solution $h$
\cite{Sa}. It has the desired behavior at infinity, but its gradient
blows up at the origin. Safonov also constructed smooth solutions in
the unit ball with the same boundary values as $h$ (see also
\cite[Introduction]{Si}). If we simply replace $h$ inside the ball
by one of these solutions, the normal derivative may jump across
the unit sphere.

Instead, we join the two solutions on a smaller annulus where they
are close in $C^2$. The cutoff introduces a small error in the
equation. Since $D^2h$ never vanishes on the annulus, we can cancel
the error by a small change in the coefficients there. This leaves
both $h$ and its coefficients unchanged outside the ball.

A related construction appears in Fischer and Otto
\cite[Proposition~21]{FO} for divergence form equations in the plane.
They smooth the coefficients near the origin and add a finite-energy
correction to the solution. The root mean square of the resulting
solution over $B_R$ grows like $R^\alpha$.

Theorem~\ref{main} settles the remaining case of the question raised
in the introduction. A bounded gradient forces every entire classical
solution of
\eqref{eq} to be affine precisely in dimensions one and two. In one
dimension the equation is just $u''=0$. For $n>3$ we take the solution
above to be independent of the last $n-3$ variables and replace $A$
by $\operatorname{diag}(A,I_{n-3})$. The gradient stays bounded, although
it no longer decays in every direction.

The rigidity of one-homogeneous solutions in $\R^3$ suggests looking
at $R^{-1}u(Rx)$ as $R\to\infty$. These dilations preserve the Lipschitz
bound. For the solution of Theorem~\ref{main} we have, locally uniformly,
\[
 R^{-1}u(Rx)\longrightarrow0,\qquad
 R^{-\alpha}u(Rx)\longrightarrow h(x),
\]
where $h$ is the $\alpha$-homogeneous extension of $u|_{\Sph}$.
Adding a linear function $\ell$ gives a solution $w=u+\ell$ with
$R^{-1}w(Rx)\to\ell(x)$ as $R\to\infty$. Its gradient even tends to
$D\ell$ at infinity, yet $w-\ell$ is unbounded.

For a fixed ellipticity ratio there is a restriction on $\alpha$.
The Krylov--Safonov estimate \cite[\S9.8]{GT} gives
$\beta=\beta(n,\Lambda/\lambda)>0$ such that
\[
 \operatorname{osc}_{B_r}u\le
 C\left(\frac rR\right)^\beta\operatorname{osc}_{B_R}u
 \qquad(0<2r\le R).
\]
If $\sup_{B_R}|u|=o(R^\beta)$, we let $R\to\infty$ with $r$ fixed and
obtain $\operatorname{osc}_{B_r}u=0$. Thus the ellipticity ratios in
Theorem~\ref{main} must tend to infinity as $\alpha\downarrow0$.

How fast can the gradient of an unbounded solution decay? If
$|Du(x)|\le C/|x|$ for $|x|\ge1$, integration along rays gives
\[
 |u(r\omega)-u(\omega)|\le\int_1^r|Du(t\omega)|\,dt
 \le C\log r\qquad (r\ge1).
\]
Logarithmic growth forces constancy for every ellipticity ratio.
Theorem~\ref{main} shows that any slower power of decay allows an
unbounded solution.

We can ask the same question in terms of integrability. Under the
change of scale $u_R(x)=u(Rx)$ we have
\[
 \|Du_R\|_{L^p(B_1)}=R^{1-3/p}\|Du\|_{L^p(B_R)}.
\]
For $p=3$ the two norms agree at every scale.

\begin{corollary}\label{cor:integrability}
Let $u$ be an entire classical solution of \eqref{eq} in $\R^3$.
If $Du\in L^p(\R^3)$ for some $1\le p\le3$, then $u$ is constant.

For each $3<p<\infty$ there are smooth uniformly elliptic coefficients
and a smooth unbounded solution of \eqref{eq} in $\R^3$ with
$Du\in L^p(\R^3)\cap L^\infty(\R^3)$.
\end{corollary}

\begin{proof}
Let $m_R$ be the average of $u$ over $B_{2R}$. Since constants solve
\eqref{eq}, we can apply the local maximum principle
\cite[Corollary~9.21]{GT} to both $u-m_R$ and $m_R-u$. This gives
\[
 \begin{aligned}
 \operatorname{osc}_{B_R}u
 &\le 2\sup_{B_R}|u-m_R|
 \le \frac{C}{R^3}\int_{B_{2R}}|u-m_R|\,dx\\
 &\le \frac{C}{R^2}\int_{B_{2R}}|Du|\,dx
 \le C R^{1-3/p}\|Du\|_{L^p(\R^3)}.
 \end{aligned}
\]
The second line follows from Poincar\'e's inequality and H\"older's
inequality. The constant $C$ is independent of $R$. For $p<3$ the
right-hand side tends to zero as $R\to\infty$. For $p=3$ the oscillation
stays bounded. Since $0\in B_R$ for every $R$, this bounds $u-u(0)$
on $\R^3$, and the Liouville theorem gives the conclusion.

Now take the solution of Theorem~\ref{main}. By smoothness it suffices
to integrate outside $B_1$, where $Du(r\omega)=r^{\alpha-1}Du(\omega)$.
In polar coordinates,
\[
 \int_{\R^3\setminus B_1}|Du|^p\,dx
 =\left(\int_{\Sph}|Du(\omega)|^p\,d\sigma(\omega)\right)
   \int_1^\infty r^{2-p(1-\alpha)}\,dr.
\]
The integral over $\Sph$ is finite and positive by \eqref{growth}.
The radial integral converges precisely when $2-p(1-\alpha)<-1$.
Thus for $1\le p<\infty$,
\[
 Du\in L^p(\R^3)\quad\Longleftrightarrow\quad p(1-\alpha)>3.
\]
For any given $p>3$ we can therefore take $0<\alpha<1-3/p$.
\end{proof}

\begin{remark}
The proof shows that $\int_{B_R}|Du|\,dx=O(R^2)$ already forces
$u$ to be constant. This includes the case $Du\in L^{3,\infty}(\R^3)$
(weak $L^3$). Indeed, if $|\{x:|Du(x)|>t\}|\le K^3t^{-3}$ for $t>0$, then
\[
 \int_{B_R}|Du|\,dx
 \le\int_0^\infty\min\{|B_R|,K^3t^{-3}\}\,dt
 =\tfrac32 K|B_R|^{2/3}.
\]
For the last equality, split the integral at $t=K|B_R|^{-1/3}$.
\end{remark}

\section{Proof of \texorpdfstring{Theorem~\ref{main}}{Theorem 1.1}}

Write $B_r=\{x\in\R^3:|x|<r\}$ and $\Sph=\partial B_1$.
On $\Sym$ we use the inner product $P:Q=\tr(PQ)$ and the Frobenius
norm $|P|=(P:P)^{1/2}$.

The following lemma collects the properties of Safonov's example we
will use. We prove it in Section~\ref{sec:approx}.

\begin{lemma}\label{lem:approx}
Let $0<\alpha<1$. There exist $h\in C(\R^3)$ and
$G\colon\R^3\setminus\{0\}\to\Sym$, both smooth away from the origin,
such that
\[
 h(r\omega)=r^\alpha h(\omega),\qquad G(r\omega)=G(\omega)
 \qquad(r>0,\ \omega\in\Sph).
\]
We have $\max_{\Sph}|h|=1$ and, for some $L<\infty$,
\[
 G:D^2h=0,\quad Dh\ne0,\quad D^2h\ne0,\quad I\le G\le L I
 \qquad\text{in }\R^3\setminus\{0\}.
\]
For each $0<\eps<1/2$ one can find $G_\eps\in C^\infty(\R^3;\Sym)$ with
\[
 I\le G_\eps\le LI,\qquad G_\eps=G\quad\text{on }\R^3\setminus B_\eps,
\]
such that the solution $h_\eps\in C^\infty(B_1)\cap C(\overline B_1)$ of
\[
 G_\eps:D^2h_\eps=0\quad\text{in }B_1,\qquad
 h_\eps=h\quad\text{on }\partial B_1
\]
converges to $h$ uniformly on $\overline B_1$ and in $C^2$ on every
compact subset of $B_1\setminus\{0\}$ as $\eps\downarrow0$.
\end{lemma}

\begin{proof}[Proof of Theorem~\ref{main}]
Take $h,G,h_\eps,G_\eps$ as in Lemma~\ref{lem:approx}. Fix the annulus
$K=\{x:1/3\le |x|\le 2/3\}$. For $\eps<1/3$, $h_\eps$ and $h$ solve
the same equation near $K$. Their difference $v_\eps=h_\eps-h$ satisfies
\[
 G:D^2v_\eps=0\quad\text{on }K,\qquad
 \|v_\eps\|_{C^2(K)}\longrightarrow0.
\]

Choose $\chi\in C^\infty_c(B_{2/3})$ equal to one in a neighborhood
of $\overline B_{1/3}$. Set $u_\eps=h+\chi v_\eps$ in $B_1$ and
$u_\eps=h$ elsewhere. Near the origin the formula simply reads
$u_\eps=h_\eps$, so $u_\eps$ is smooth on $\R^3$.

Let $H_\eps=D^2u_\eps$. On $K$ the product rule gives
\[
 H_\eps-D^2h
 =\chi D^2v_\eps+D\chi\otimes Dv_\eps
   +Dv_\eps\otimes D\chi+v_\eps D^2\chi.
\]
Since $\chi$ is fixed,
\begin{equation}\label{conv}
 \delta_\eps:=\max_K |H_\eps-D^2h|
 \le C_\chi\|v_\eps\|_{C^2(K)}\longrightarrow0.
\end{equation}
To compute the error $f_\eps=G_\eps:H_\eps$ on $K$, we contract the
same identity with $G_\eps=G$. Both $G:D^2h$ and $G:D^2v_\eps$ vanish,
leaving
\begin{equation}\label{err}
 \begin{aligned}
 f_\eps&=G:(H_\eps-D^2h)\\
       &=2D\chi\cdot G Dv_\eps+v_\eps\,G:D^2\chi.
 \end{aligned}
\end{equation}
In $B_{1/3}$ the error vanishes by the equation for $h_\eps$, and
outside $B_{2/3}$ it vanishes by the equation for $h$. Since $\chi$
is constant near each boundary sphere of $K$, \eqref{err} shows that
$\operatorname{supp}f_\eps\subset\operatorname{int}K$.

We keep $u_\eps$ fixed and look for the smallest correction to $G$
on $K$ that cancels this error. Any symmetric matrix
$E$ with $(G+E):H_\eps=0$ must satisfy
\[
 |f_\eps|=|E:H_\eps|\le |E|\,|H_\eps|.
\]
If $H_\eps\ne0$, the choice $E=-f_\eps H_\eps/|H_\eps|^2$ gives equality.
Thus the correction of least norm is obtained by projecting $G$
orthogonally onto $H_\eps^\perp$. We use the notation
\begin{equation}\label{proj}
 \Pi_M B=B-\frac{B:M}{|M|^2}M,\qquad 0\ne M\in\Sym.
\end{equation}
The same projection appears in Le, Sun and Tran
\cite[v1, proof of Lemma~2.2]{LST}. It only requires $H_\eps\ne0$.
The Hessian need not be invertible.

By Lemma~\ref{lem:approx}, $m:=\min_K|D^2h|>0$.
By \eqref{conv} we may choose $\eps<1/3$ so small that
$\delta_\eps\le m/(4\sqrt3\,L)$. Then
\[
 |H_\eps|\ge |D^2h|-|H_\eps-D^2h|
 \ge m-\delta_\eps\ge m/2\qquad\text{on }K.
\]
We can therefore define
\[
 A_\eps(x)=
 \begin{cases}
  \Pi_{H_\eps(x)}G(x), & x\in K,\\
  G_\eps(x), & x\notin K.
 \end{cases}
\]
Near $\partial K$ the two formulas agree, since $G_\eps=G$ and
$f_\eps=0$ there. Hence $A_\eps$ is smooth, and by construction
$A_\eps:D^2u_\eps=0$ throughout $\R^3$.

It remains to check ellipticity. Using \eqref{err} and
$|G|\le\sqrt3\,L$, we obtain on $K$
\[
 \normop{A_\eps-G_\eps}
 \le |A_\eps-G_\eps|
 =\frac{|G:(H_\eps-D^2h)|}{|H_\eps|}
 \le\frac{2\sqrt3\,L}{m}\,\delta_\eps\le\frac12.
\]
Off $K$ the difference is zero. For every $\xi\in\R^3$ we therefore have
\[
 \big|\xi\cdot(A_\eps-G_\eps)\xi\big|
 \le\normop{A_\eps-G_\eps}|\xi|^2\le\tfrac12|\xi|^2.
\]
Together with $I\le G_\eps\le LI$ this yields
\[
 \tfrac12 I\le A_\eps\le (L+\tfrac12)I\qquad\text{in }\R^3.
\]
Set $A=A_\eps$ and $u=u_\eps$.

Since $u=h$ and $A=G$ for $|x|\ge2/3$, the homogeneity relations
follow at once. Differentiating $h(rx)=r^\alpha h(x)$ with respect
to $x$ gives $rDh(rx)=r^\alpha Dh(x)$. In particular, for $r\ge1$,
\[
 \max_{|x|=r}|u(x)|=r^\alpha,\qquad
 |Du(r\omega)|=r^{\alpha-1}|Dh(\omega)|.
\]
By Lemma~\ref{lem:approx}, $Dh$ never vanishes on $\Sph$. Thus
\eqref{growth} holds with $c=\min_{\Sph}|Dh|>0$ and $C=\max_{\Sph}|Dh|$.
In particular, $Du$ is bounded and tends to zero at infinity. An affine
function with this property would be constant, contrary to \eqref{growth}.

Finally, $g=u-h$ is continuous and compactly supported. Hence
\[
 |R^{-\alpha}u(Rx)-h(x)|=R^{-\alpha}|g(Rx)|
 \le R^{-\alpha}\norminf{g}.
\]
Thus $R^{-\alpha}u(R\,\cdot)\to h$ uniformly on $\R^3$. Since $h$ is
bounded on compact sets and $R^{\alpha-1}\to0$, we also obtain
$R^{-1}u(R\,\cdot)\to0$ locally uniformly.
\end{proof}

\section{Safonov's approximation}\label{sec:approx}

\begin{proof}[Proof of Lemma~\ref{lem:approx}]
Let $T(x_1,x_2,x_3)=(x_2,x_1,-x_3)$. For every $0<\alpha<1$,
Safonov \cite[\S\S5--8]{Sa} constructs a smooth function $\varphi$ on
$\Sph$ with $\varphi(T\omega)=-\varphi(\omega)$ and
$\max_{\Sph}|\varphi|=1$. For each $\omega\in\Sph$ we can choose a unit vector
$\tau\perp\omega$ so that along the great circle
$\gamma(t)=\omega\cos t+\tau\sin t$ the function $q(t)=\varphi(\gamma(t))$
satisfies
\begin{equation}\label{angular}
 \alpha q q''+(1-\alpha)(q')^2+\alpha^2 q^2>0\qquad\text{at }t=0.
\end{equation}
This is condition (5.1) of \cite{Sa}. To see the equivalence, let
$V(x)=\varphi(x/|x|)$. Since $DV(\omega)\cdot\omega=0$, we have
$q''(0)=\tau\cdot D^2V(\omega)\tau$. Safonov takes $\alpha=\beta_0/2$
in \cite[\S2]{Sa} to rule out a H\"older estimate with exponent
$\beta_0$, but the construction in \cite[\S8]{Sa} works for every
$0<\alpha<1$.

Set $h(0)=0$ and $h(r\omega)=r^\alpha\varphi(\omega)$ for $r>0$.
Then $|h(x)|\le |x|^\alpha$, so $h$ is continuous at the origin.

To see why the Hessian has eigenvalues of both signs, we follow
Safonov \cite[Lemma~5.1]{Sa} and work in the plane spanned by
$\omega$ and $\tau$. Write $M=D^2h(\omega)$. Euler's identity
$x\cdot Dh(x)=\alpha h(x)$ and its derivative give
\[
 Dh(\omega)\cdot\omega=\alpha q(0),\qquad
 M\omega=(\alpha-1)Dh(\omega).
\]
Since $\gamma'(0)=\tau$ and $\gamma''(0)=-\omega$, the chain rule gives
\[
 q'(0)=Dh(\omega)\cdot\tau,\qquad
 q''(0)=\tau\cdot M\tau-Dh(\omega)\cdot\omega .
\]
On this plane the quadratic form associated with $M$ has matrix
\[
 N=\begin{pmatrix}
  \alpha(\alpha-1)q & (\alpha-1)q'\\
  (\alpha-1)q' & q''+\alpha q
 \end{pmatrix}
\]
in the basis $(\omega,\tau)$, with $q,q',q''$ evaluated at zero.
By \eqref{angular},
\[
 \begin{aligned}
 \det N
 &=\alpha(\alpha-1)q(q''+\alpha q)-(\alpha-1)^2(q')^2\\
 &=-(1-\alpha)\big(\alpha q q''+(1-\alpha)(q')^2+\alpha^2q^2\big)<0.
 \end{aligned}
\]
Thus $M$ has eigenvalues of both signs.

The same computation shows that $Dh(\omega)\ne0$. If the
radial derivative is zero, then $\alpha q(0)=0$, so \eqref{angular}
reduces to $(1-\alpha)q'(0)^2>0$. Thus the derivative along $\tau$
is nonzero. Since
\[
 Dh(r\omega)=r^{\alpha-1}Dh(\omega),\qquad
 D^2h(r\omega)=r^{\alpha-2}D^2h(\omega),
\]
both conclusions hold everywhere off the origin.

We choose the coefficients on $\Sph$ using \eqref{proj}, following
the idea of \cite[Lemma~3.1]{Sa}. Let $M(\omega)=D^2h(\omega)$.
At a fixed point $\omega_0$ we seek a matrix $B_0\ge I$ orthogonal to
$M_0=M(\omega_0)$. If $\tr M_0=0$, take $B_0=I$. Otherwise choose a unit
vector $e$ for which $e\cdot M_0e$ and $\tr M_0$ have opposite signs.
Then
\[
 s=-\frac{\tr M_0}{e\cdot M_0e}>0,\qquad
 B_0=I+s\,e\otimes e,\qquad
 B_0:M_0=\tr M_0+s\,e\cdot M_0e=0.
\]

As $\omega$ moves away from $\omega_0$, the matrix $B_0$ may lose
orthogonality to $M(\omega)$. Projecting it gives a smooth field
$\Pi_{M(\omega)}B_0$ which equals $B_0$ at $\omega_0$ and hence is
bounded below by $\tfrac12 I$ in a neighborhood of $\omega_0$.
Choose finitely many such neighborhoods covering $\Sph$, with
corresponding matrices $B_j$ and a subordinate smooth partition of
unity $\{\rho_j\}$. Set
\[
 B(r\omega)=2\sum_j \rho_j(\omega)\,\Pi_{M(\omega)}B_j,\qquad r>0.
\]
Every summand is orthogonal to $M(\omega)$. Moreover, for $\xi\in\R^3$,
\[
 \xi\cdot B(r\omega)\xi
 \ge 2\sum_j\rho_j(\omega)\,\tfrac12|\xi|^2=|\xi|^2.
\]
Compactness of $\Sph$ gives $B\le LI$ for some $L<\infty$.
Consequently $B:D^2h=0$ and $I\le B\le LI$ off the origin.

To make the approximations vanish at the origin, we use the symmetry
of $h$ under $T$. We impose the corresponding symmetry on $B$ by averaging.

Differentiating $h(Tx)=-h(x)$ twice gives
$T^\top D^2h(Tx)T=-D^2h(x)$. Since $T$ is orthogonal,
\[
 \begin{aligned}
 (T^\top B(Tx)T):D^2h(x)
 &=B(Tx):\big(TD^2h(x)T^\top\big)\\
 &=-B(Tx):D^2h(Tx)=0.
 \end{aligned}
\]
Hence the average
\[
 G(x)=\tfrac12\big(B(x)+T^\top B(Tx)T\big)
\]
still satisfies $G:D^2h=0$ and $I\le G\le LI$. Since $T^2=I$, we also
have $G(Tx)=TG(x)T^\top$.

Following \cite[\S2]{Sa}, choose a radial $\eta\in C^\infty_c(B_1)$
with $0\le\eta\le1$ and $\eta=1$ near zero. For $x\ne0$ define
\[
 G_\eps(x)=\eta(x/\eps)I+\big(1-\eta(x/\eps)\big)G(x)
\]
and put $G_\eps(0)=I$. This field is smooth, agrees with $G$ off
$B_\eps$ and satisfies the same ellipticity bounds. Since $\eta$ is
radial, $G_\eps(Tx)=TG_\eps(x)T^\top$.

Let $h_\eps$ solve the Dirichlet problem
\[
 G_\eps:D^2h_\eps=0\quad\text{in }B_1,\qquad
 h_\eps=\varphi\quad\text{on }\partial B_1.
\]
The smoothness of the data gives a unique solution in
$C^\infty(B_1)\cap C(\overline B_1)$ \cite[\S\S6.3--6.4]{GT}.
Now $w(x)=-h_\eps(Tx)$ has the same boundary values, and
\[
 \begin{aligned}
 G_\eps(x):D^2w(x)
 &=-G_\eps(x):\big(T^\top D^2h_\eps(Tx)T\big)\\
 &=-G_\eps(Tx):D^2h_\eps(Tx)=0.
 \end{aligned}
\]
Uniqueness gives $h_\eps(x)=-h_\eps(Tx)$. In particular $h_\eps(0)=0$.

The maximum principle gives $\norminf{h_\eps}\le1$. Applying the
interior H\"older estimate \cite[\S9.8]{GT} at the origin, we obtain
\[
 \sup_{\overline B_\eps}|h_\eps|
 =\sup_{\overline B_\eps}|h_\eps-h_\eps(0)|
 \le C\eps^\beta\qquad(0<\eps<1/2),
\]
where $C$ and $\beta>0$ depend only on $L$ and the dimension. In
particular, we need no bounds on the derivatives of $G_\eps$.

On $B_1\setminus\overline B_\eps$ the difference $v_\eps=h_\eps-h$
solves $G:D^2v_\eps=0$ and vanishes on the outer sphere. By the
maximum principle, $|v_\eps|$ takes its maximum over the closed annulus
on the inner sphere. Hence
\[
 \max_{\overline B_1}|v_\eps|=\max_{\overline B_\eps}|v_\eps|
 \le C\eps^\beta+\eps^\alpha.
\]

Finally, fix a compact set $K$ and an open set $U$ with
$K\Subset U\Subset B_1\setminus\{0\}$. As Safonov observed in
\cite[Remark~8.1]{Sa}, we can now pass to second derivatives.
Indeed, for $\eps<\operatorname{dist}(0,U)$ we have $G:D^2v_\eps=0$
in $U$, with $G$ fixed and smooth. The interior Schauder estimate
\cite[\S6.1]{GT} gives
\[
 \|v_\eps\|_{C^2(K)}
 \le C_{K,U,G}\|v_\eps\|_{L^\infty(U)}
 \le C'_{K,U,G}(\eps^\beta+\eps^\alpha)
 \longrightarrow0.\qedhere
\]
\end{proof}

\medskip
\noindent\textbf{Use of artificial intelligence.}
OpenAI's ChatGPT was used to assist with drafting and revising
parts of the manuscript, checking mathematical arguments and
references, and preparing the \LaTeX{} source.

\end{document}